\documentclass[11pt,a4paper]{article}
\usepackage[T1]{fontenc}
\usepackage{amsmath,amssymb,amsthm}
\usepackage[left=27mm,right=27mm,top=24mm,bottom=25mm]{geometry}
\usepackage[hidelinks]{hyperref}
\hypersetup{
  pdftitle={Distribution of large character sums},
  pdfauthor={Zikang Dong, Weijia Wang, Hao Zhang, and Shengbo Zhao}
}
\newcommand{\ee}{\mathrm e}
\newcommand{\dd}{\mathop{}\!\mathrm d}
\newcommand{\sm}{\mathcal S}
\newcommand{\PP}{\mathbb P}
\newcommand{\EE}{\mathbb E}
\newtheorem{theorem}{Theorem}
\newtheorem{lemma}[theorem]{Lemma}

\newcommand{\ind}{\mathbf 1}
\allowdisplaybreaks[1]
\title{Distribution of large character sums}
\author{Zikang Dong, Weijia Wang, Hao Zhang, and Shengbo Zhao}
\date{}
\makeatletter
\renewcommand{\@maketitle}{\begin{center}\vspace*{.3em}{\LARGE\@title\par}
  \medskip{\large\@author\par}\end{center}}
\makeatother
\newcommand{\address}[1]{\par\addvspace{.7\baselineskip}\noindent#1\par\nobreak}
\newcommand{\email}[1]{\noindent\href{mailto:#1}{#1}\par}
\begin{document}
\maketitle
\begin{abstract}
We determine the asymptotic behaviour of the upper tail of the normalised maximum
of a Dirichlet character sum in two families: non-principal characters modulo a
large prime and primitive quadratic characters of varying conductor. Taking the
threshold to be \(t\) for odd characters and \(t/\sqrt3\) for even characters,
we show that the negative logarithm of each tail probability is asymptotic to
\(c\,\ee^t/t\) for an explicit constant \(c\) determined by the exponential
moment at a prime. In both families the odd and even constants differ by the
factor \(\exp(-\ee^{-\gamma}\log 2)\). We also establish one-sided error
estimates for the odd tails and show that, for almost all characters in either
even tail, the normalised sum at one third of the conductor is within \(o(1)\)
of the normalised maximum.
\end{abstract}
\setcounter{tocdepth}{2}
\tableofcontents
\clearpage
\section{The two distribution laws}\label{sec:laws}
For a primitive non-principal Dirichlet character \(\chi\) of conductor \(q\),
set
\[
 S_\chi(u)=\sum_{n\le u}\chi(n),\qquad
 m(\chi)=\frac{\pi}{\ee^\gamma\sqrt q}\max_{1\le u\le q}|S_\chi(u)|,
\]
where \(\gamma\) is Euler's constant. For a prime \(q>3\), let
\(\Phi_q^\pm(\tau)\) be the number of non-principal characters of parity
\(\pm1\) modulo \(q\) satisfying \(m(\chi)>\tau\), divided by \((q-1)/2\), and
put \(\Phi_q=(\Phi_q^-+\Phi_q^+)/2\).

In the quadratic family, let \(\chi_d(n)=(d/n)\) be the Kronecker character
associated with a fundamental discriminant \(d\ne1\), write
\(\mathcal F^\pm(x)=\{d:0<\pm d\le x\}\) for the fundamental discriminants of
each sign, and let \(\Psi_x^\pm(\tau)\) be the proportion of
\(d\in\mathcal F^\pm(x)\) with \(m(\chi_d)>\tau\). Note that \(\chi_d\) is odd
when \(d<0\) and even when \(d>0\).

Denote by \(\xi_3(n)=(n/3)\) the non-principal character modulo \(3\).
Set \(\eta=\ee^{-\gamma}\log 2\). The constants \(A=0.08932652234\ldots\) and
\(B_0=0.81878014017\ldots\) are defined in \eqref{eq:constants}.

\begin{theorem}\label{thm:fixed}
Let \(q\to\infty\) through the primes, \(t\to\infty\) and
\(\Delta=\log\log q-t\to\infty\). Then
\begin{align}
 -\log\Phi_q^-(t)
   &=\frac{\ee^{t+A-\eta}}{t}
     \left(1+O(t^{-1/2}+\ee^{-\Delta/2})\right),\label{main:fixedodd}\\
 -\log\Phi_q^+\!\left(t/\sqrt3\right)
   &=\frac{\ee^{t+A}}{t}\bigl(1+o(1)\bigr).\label{main:fixedeven}
\end{align}
The asymptotic \eqref{main:fixedodd} also holds for \(-\log\Phi_q(t)\), and
\[
 -\log\Phi_q^-(t)\ge\frac{\ee^{t+A-\eta}}{t}
 \left(1-O\left(\frac{(\log t)^2}{t}+\ee^{-\Delta}\right)\right).
\]
Furthermore, for all but a proportion \(o(1)\) of the even characters with
\(m(\chi)>t/\sqrt3\),
\begin{equation}\label{main:height}
 0\le m(\chi)-\frac{\sqrt3}{2\ee^\gamma}|L(1,\chi\xi_3)|=o(1),
\end{equation}
uniformly over such characters.
\end{theorem}

\par\nopagebreak[4]
\begin{theorem}\label{thm:quad}
Let \(\log_j\) denote the \(j\)-fold iterated natural logarithm and set
\(R(x)=\log_2x+\log_5x-\log_4x\). There is an absolute constant \(C>0\) such
that, uniformly as \(t\to\infty\) with \(t\le R(x)-C\),
\begin{align}
 -\log\Psi_x^-(t)
   &=\frac{\ee^{t-\eta-B_0}}{t}\bigl(1+o(1)\bigr),\label{main:quadodd}\\
 -\log\Psi_x^+\!\left(t/\sqrt3\right)
   &=\frac{\ee^{t-B_0}}{t}\bigl(1+o(1)\bigr).\label{main:quadeven}
\end{align}
For negative discriminants we also have
\begin{equation}\label{main:quadlower}
 -\log\Psi_x^-(t)\le\frac{\ee^{t-\eta-B_0}}{t}\bigl(1+O(1/t)\bigr).
\end{equation}
Moreover, for all but a proportion \(o(1)\) of the positive fundamental
discriminants \(d\le x\) with \(m(\chi_d)>t/\sqrt3\),
\begin{equation}\label{main:quadheight}
 0\le m(\chi_d)-\frac{\sqrt3}{2\ee^\gamma}|L(1,\chi_d\xi_3)|=o(1),
\end{equation}
uniformly over such discriminants.
\end{theorem}

In the ranges of Theorems~\ref{thm:fixed} and~\ref{thm:quad}, each
tail probability \(P\) satisfies \(-\log P\sim c\,\ee^t/t\) with threshold and
leading coefficient \(c\) as listed in Table~\ref{tab:rates}.
\begin{center}
\refstepcounter{table}\label{tab:rates}
{\small\textbf{Table \thetable.} Leading coefficient \(c\) by family and parity.}\par\smallskip
\renewcommand{\arraystretch}{1.22}
\begin{tabular}{lcc}
\hline
Family & Odd, threshold \(t\) & Even, threshold \(t/\sqrt3\)\\
\hline
Characters modulo a prime \(q\) & \(\ee^{A-\eta}\approx0.740931\) & \(\ee^A\approx1.093438\)\\
Quadratic characters, \(|d|\le x\) & \(\ee^{-B_0-\eta}\approx0.298808\) & \(\ee^{-B_0}\approx0.440969\)\\
\hline
\end{tabular}
\end{center}

Double-exponential bounds for both families were established by Bober,
Goldmakher, Granville and Koukoulopoulos (BGGK) \cite[Theorems 1.1--1.3]{BGGK}
and by Lamzouri \cite[Theorems 1.1--1.2]{Lam}. Their lower bounds for the tail
probabilities already featured all four constants in Table~\ref{tab:rates},
with relative error \(O((\log t)^2/\sqrt t)\) in the exponent for negative
discriminants. On the other hand, the upper bounds for \(\Phi_q(t)\) and
\(\Psi_x^-(t)\) carried the smaller constants \(\exp(-2-\eta)\) and
\(\exp(-2-\eta-\log 2)\), respectively, while in both even families an
unspecified power of \(t\) appeared in the denominator. Theorems~\ref{thm:fixed}
and~\ref{thm:quad} show that the constants in Table~\ref{tab:rates} are sharp
at the logarithmic scale.

The proofs rely on isolating the contribution of primes in a short band around
\(\ee^t\) inside the smooth part of P\'olya's Fourier expansion, after removing
an exceptional set on which the non-smooth terms are not small. For odd
characters modulo a prime, high moments of the prime sum are evaluated by
orthogonality and bounded via the power series of the modified Bessel function
\(I_0\). For quadratic characters of either parity, averaging over residue
classes bounds the exponential moment by a product of hyperbolic cosines. In
both odd cases the Fourier kernel \(1-\cos(2\pi u)\) accounts for the shift
\(\eta=\ee^{-\gamma}\log 2\).

In the even families, the structure theorems of BGGK \cite[Theorem 2.3]{BGGK}
and Dong, Wang and Zhang \cite[Theorem 1.3]{DWZ} show that, for almost all
characters in the tail, a maximising endpoint lies close to \(1/3\) or \(2/3\).
The identity \(\sin(2\pi n/3)=(\sqrt3/2)\xi_3(n)\) explains the factor
\(\sqrt3\) in the threshold. Comparing the truncated sine sum at this endpoint
with \(L(1,\chi\xi_3)\) refines the additive error in the normalised height
from \(O(\log t)\) to \(o(1)\), which for a fixed prime modulus immediately
yields \eqref{main:fixedeven} from the known distribution of \(L(1,\chi\xi_3)\).

\section{Smooth sums and the contribution of one prime}\label{sec:common}
Throughout, we write \(e(u)=\exp(2\pi i u)\),
\(\sm(y)=\{n\ge1:P^+(n)\le y\}\) for the \(y\)-smooth integers (where
\(P^+(n)\) is the largest prime factor of \(n\) and \(P^+(1)=1\)), and
\(J_y=\sum_{n\in\sm(y)}1/n=\prod_{p\le y}(1-1/p)^{-1}\). We denote by
\(\PP_\pm\) the probability measure on the parity class under consideration and
by \(\EE\) expectation with respect to the ambient measure.

\paragraph{The two kernels and angle discretisation.}
Let \(K(u)=1-\cos(2\pi u)\). By the proof of
\cite[Corollary 3.5, pp.~1776--1777]{BGGK}, uniformly in \(\beta\in\mathbb R\),
\begin{equation}\label{eq:envelope}
 \sum_{a\in\sm(v)}\frac{K(a\beta)}a
 \le \ee^\gamma\log v+\log 2+O\left(\frac{\log\log v}{\log v}\right).
\end{equation}
Since \(K\ge0\), the same bound applies to the modulus of the sum weighted by
any sequence of complex numbers in the unit disc. For even characters at
\(a/3\) with \(3\nmid a\), the identity
\(\sin(2\pi an/3)=(\sqrt3/2)\xi_3(a)\xi_3(n)\) eliminates multiples of \(3\),
leaving harmonic mass \((2/3)J_v\). By Mertens' product formula with the prime
number theorem error term, \(J_v=\ee^\gamma\log v+o(1)\).

When \(\log Y=t+O(\log t)\), rounding the angle \(\beta\) to a finite mesh
introduces an error \(O(t^{-2})\) in any \(Y\)-smooth harmonic sum with either
kernel. Indeed, putting \(U=Y^{4\log t}\), the smooth reciprocal mass beyond
\(U\) is \(O(t^{-2})\) by \cite[Lemma 3.2]{BGGK}. Truncating at \(U\) and
restricting \(\beta\) to a mesh of spacing \(U^{-2}\) yields an error
\(O(t^{-2}+U^{-1})\), since the derivative of the truncated sum has modulus at
most \(2\pi U\). The resulting mesh has logarithmic size \(O(t\log t)\).

\begin{lemma}\label{lem:band}
Let \(t,H\to\infty\) with \(H=O(\log t)\), and set \(v=\ee^{t-H}\),
\(Y=\ee^{t+H}\) and \(\mathcal P=\{p:v<p\le Y\}\). Suppose \(f\) is completely
multiplicative with \(|f|\le1\) and \(|w(n)|\le2\), and put
\(A_j=\sum_{a\in\sm(v)}f(a)w(aj)/a\). Then
\[
 \sum_{n\in\sm(Y)}\frac{f(n)w(n)}n
 = A_1+\sum_{p\in\mathcal P}\frac{f(p)A_p}{p}+O(H^2/t).
\]
In particular, if \(|A_j|\le B\) for \(j=1\) and all \(j\in\mathcal P\) (with
\(B>0\)), and the left-hand side has modulus exceeding \(bt-r\), then for some
absolute constant \(C>0\),
\[
 \left|\sum_{p\in\mathcal P}\frac{A_p f(p)}{Bp}\right|
 >\frac{bt-r-CH^2/t}{B}-1.
\]
\end{lemma}
\begin{proof}
Write \(n=ad\) with \(a\in\sm(v)\) and all prime factors of \(d\) in
\(\mathcal P\). Partial summation gives
\(D=\sum_{p\in\mathcal P}p^{-1}\ll H/t\). The reciprocal sum over all \(d\)
with at least two prime factors (counted with multiplicity) is at most
\(D^2/(1-D)\), so multiplying by \(J_v\) gives a total contribution
\(O(J_v D^2)=O(H^2/t)\). The cases \(d=1\) and \(d=p\) furnish the main terms,
and the second assertion follows from the triangle inequality.
\end{proof}

\begin{lemma}\label{lem:integral}
With \(v,Y,H,t\) as in Lemma~\ref{lem:band}, let \(X=c\ee^t\) for a fixed
\(c>0\). Put \(F_{\mathrm{circ}}(u)=\log I_0(u)\) and
\(F_{\mathrm{real}}(u)=\log\cosh u\), where \(I_0\) is the modified Bessel
function of order zero, and define
\[
 J(F)=\int_0^1\frac{F(u)}{u^2}\dd u+
           \int_1^\infty\frac{F(u)-u}{u^2}\dd u .
\]
Then the constants of Theorems~\ref{thm:fixed} and~\ref{thm:quad} satisfy
\begin{equation}\label{eq:constants}
 A=-1-J(F_{\mathrm{circ}}),\qquad
 B_0=1+J(F_{\mathrm{real}})
 =\int_0^1\frac{\tanh u}{u}\dd u+
    \int_1^\infty\frac{\tanh u-1}{u}\dd u .
\end{equation}
Moreover, for \(F\in\{F_{\mathrm{circ}},F_{\mathrm{real}}\}\),
\[
 \sum_{v<p\le Y} F(X/p)=\frac Xt\left(H+\log c+J(F)
       +O_c\left((1+H)\ee^{-H}+\frac{H^2}{t}\right)\right).
\]
\end{lemma}
\begin{proof}
From the power series of \(I_0(u)=\sum_{j\ge0}(u/2)^{2j}/(j!)^2\) and
\(\cosh u\), both functions satisfy \(F(u)=O(u^2)\) as \(u\to0\),
\(0\le F'(u)\le1\) and \(F(u)=u+O(\log(2u))\) for \(u\ge1\). (In the Bessel
case, the upper bound follows from
\(I_0(u)=\pi^{-1}\int_0^\pi\exp(u\cos\theta)\dd\theta\), and restricting the
integral to \([0,u^{-1/2}]\) gives the lower bound.) Splitting the integral at
\(u=2\) recovers the expression for \(A\) in \cite[(1.3)]{BGGK}. Writing
\(r(u)=I_0'(u)/I_0(u)\), integrating by parts on each interval and substituting
\(u=1/s\) on \([1,\infty)\) yields
\[
 A=\int_0^1\frac{1-r(1/s)}s\dd s-\int_0^1\frac{r(s)}s\dd s
   =0.08932652234\ldots,
\]
which corrects the decimal approximation printed in \cite[(1.3)]{BGGK}.
Integration by parts for \(\log\cosh u\) likewise gives the expression for
\(B_0\) in \cite[(1.5)]{Lam}.

By the prime number theorem with remainder \(O(z\exp(-b\sqrt{\log z}))\) and
partial summation, using \(|(\dd/\dd z)F(X/z)|\le X/z^2\), we obtain
\[
 \sum_{v<p\le Y}F(X/p)
 =\int_v^Y\frac{F(X/z)}{\log z}\dd z+O_c\bigl(X(1+H)\exp(-b_1\sqrt t)\bigr).
\]
Since \(F(X/z)\le X/z\), replacing \(\log z\) by \(t\) incurs an error
\(O(XH^2/t^2)\). Substituting \(u=X/z\) and dividing by \(X/t\) leaves
\(\int_{c\ee^{-H}}^{c\ee^H}F(u)\dd u/u^2\). Subtracting \(u\) on \(u\ge1\)
extracts the term \(H+\log c\), and the asymptotic estimates for \(F\) bound
the tails of the remaining integral by \(O_c((1+H)\ee^{-H})\).
\end{proof}

\section{The Fourier expansion near denominator three}\label{sec:endpoint}
The next lemma allows us to replace a phase \(\alpha\) close to \(a/3\) by
\(a/3\) inside a smooth Fourier sum, truncating at the scale of the
approximation error \(|3\alpha-a|^{-1}\).

\begin{lemma}\label{lem:endpoint}
Let \(y\to\infty\), \(\ell=\log y\), \(a\in\{1,2\}\) and
\(N=|3\alpha-a|^{-1}\) (with \(N=\infty\) if \(3\alpha=a\)). Suppose that
\[
 T_y(N):=\sum_{\substack{n>N,\;n\in\sm(y)\\3\nmid n}}\frac1n
          \ll\log\ell .
\]
Let \(w>1\) satisfy \(w\log w=\log\ell+2\log\log\ell\), and set \(W=y^w\) and
\(L=\lfloor\min(N,W)\rfloor\). Uniformly over all completely multiplicative
functions \(f\) with \(|f|\le1\),
\[
 \sum_{n\in\sm(y)}\frac{f(n)e(\pm n\alpha)}n
   =\sum_{\substack{n\le L\\n\in\sm(y)}}
            \frac{f(n)e(\pm na/3)}n+o(1).
\]
Furthermore, the smooth reciprocal mass beyond \(W\) is \(o(1)\), and whenever
\(N<W\),
\[
 z^{-1}\#\{n\le z:n\in\sm(y)\}\le\ell^{-1+o(1)}
\]
uniformly for \(N/y\le z\le 2W\).
\end{lemma}
\begin{proof}
Set \(U=\log\ell/\log\log\ell\), so that \(w\sim U\). We first deduce from the
hypothesis on \(T_y(N)\) that \(\log N/\ell\ge(1-o(1))U\). Fix
\(0<\varepsilon<1/2\) and consider products of
\(k=\lfloor(1-\varepsilon)U\rfloor\) distinct primes in \((y^{1-\varepsilon},y]\)
with an integer \(m\le y^{1-\varepsilon}\) satisfying \(3\nmid m\). Every such
product exceeds \(y^{(1-\varepsilon)k}\), and unique factorisation determines
the \(k\) large primes up to permutation. By the prime number theorem and the
fact that \(k/y^{1-\varepsilon}=o(1)\), the reciprocal sum of the primes in
\((y^{1-\varepsilon},y]\) remains bounded below by a constant
\(c_\varepsilon>0\) even after deleting any \(k\) of them. Summing reciprocals
and applying Stirling's formula therefore gives a lower bound
\(\gg_\varepsilon\ell c_\varepsilon^k/k!=\ell^{\varepsilon+o(1)}\) for the
harmonic mass of these products. The bound \(T_y(N)\ll\log\ell\) thus forces
\(N\ge y^{(1-\varepsilon)k}\) for sufficiently large \(y\); letting
\(\varepsilon\to0\) gives the claimed lower bound on \(\log N\).

By \cite[Lemma 3.2 and (3.2)]{BGGK}, the smooth reciprocal mass beyond \(W\) is
\(O(\ell/w^w+\exp(-\sqrt\ell))=o(1)\), and the proportion of \(y\)-smooth
integers up to \(y^u\) is \(O(u^{-u})\) for \(1\le u\le\sqrt\ell\). When
\(N<W\), the lower bound just proved implies \((\log z)/\ell\sim U\) uniformly
for \(z\in[N/y,2W]\), yielding the asserted density estimate. Replacing
\(\alpha\) by \(a/3\) for \(n\le L\) introduces an error
\(O(\#\{n\le L:n\in\sm(y)\}/N)=o(1)\), using the density bound at \(W\) and
\(W/N\le1\) when \(N\ge W\) (and nothing if \(N=\infty\)).

It remains to bound the sum over \(N<n\le W\) when \(N<W\). Put
\(R=\ell^{10}\). Summing the density estimate over dyadic intervals in
\((N,\min(2NR,W)]\) bounds the reciprocal mass there by
\(O(\log R)\ell^{-1+o(1)}=o(1)\). If \(2NR<W\), Dirichlet's approximation
theorem gives a reduced fraction \(b/r\) with \(1\le r\le Q=\lfloor2N\rfloor\)
and \(|r\alpha-b|\le1/Q\). Since \(|3\alpha-a|=1/N>1/Q\), we have
\(b/r\ne a/3\), so \(1\le|3b-ra|\le3/Q+r/N\). Hence \(r\asymp N\) and
\(|\alpha-b/r|\le1/r^2\). For \(s\ge2NR\) we have \(2\le R\le r\le s/R\), so
the Montgomery--Vaughan estimate \cite[Lemma 4.2]{GS} applied to
\(f(n)\ind_{n\in\sm(y)}\) yields
\[
 \sum_{n\le s}f(n)\ind_{n\in\sm(y)}e(\pm n\alpha)
 \ll \frac{s}{\log s}+\frac{s(\log R)^{3/2}}{\sqrt R}.
\]
Partial summation over \(2NR<n\le W\) bounds the remaining contribution by
\[
 \ll\frac1{\log N}+\log\frac{\log W}{\log N}
       +\frac{(\log R)^{3/2}}{\sqrt R}\log W=o(1),
\]
since \(\log W/\log N\to1\) when \(N<W\).
\end{proof}

\section{Odd characters of prime modulus}\label{sec:fxod}
Set \(t=\tau\), \(T=\ee^t/t\) and \(\Delta=\log\log q-t\). In the regime
\(t,\Delta\to\infty\), define
\[
 H=2\min(\log t,\Delta),\quad v=\ee^{t-H},\quad Y=\ee^{t+H},
 \quad \delta=2\ee^{-H/2},\quad E=\frac{(\log t)^2}{t}+\ee^{-\Delta},
\]
so that \(\delta+H^2/t+(1+H)\ee^{-H}\ll E\). Write
\(\mathcal P=\{p:v<p\le Y\}\) and \(K(u)=1-\cos(2\pi u)\).

\subsection{Fixing the small-prime phases}
Set \(z_q=q^{11/21}\). For sufficiently large parameters we have \(Y<z_q\) and
\(1/\log Y\le\delta\le1\), so \cite[Theorem 4.2]{BGGK} shows that the
proportion of characters modulo \(q\) for which
\[
 \sup_{\alpha\in[0,1]}\left|\sum_{\substack{n\le z_q\\n\notin\sm(Y)}}
   \frac{\chi(n)e(n\alpha)}n\right|>\ee^\gamma\delta
\]
is
\[
 \ll \exp\bigl(-(1+o(1))\delta^2 Y/\log Y\bigr)+q^{-1/(500\log\log q)}
 \ll \ee^{-2T},
\]
since \(\delta^2 Y/\log Y=(4+o(1))T\) and
\(\log q/(500T\log\log q)=\ee^\Delta t/(500(t+\Delta))\to\infty\). The same
bound holds within the odd characters.

For every remaining odd character, pairing opposite frequencies in P\'olya's
expansion \cite[(1.9), (4.2)]{BGGK} introduces the real kernel \(K\) with
uniform error \(O(\delta+q^{-1/43})\) in the normalised sum (and conjugating
\(\chi\) does not change the modulus). Thus \(m(\chi)>t\) implies that some
\(\alpha\) in the mesh \(\mathcal D\) of Section~\ref{sec:common} (with cutoff
\(Y^{4\log t}<z_q\) and \(\log|\mathcal D|\ll t\log t\)) satisfies
\[
 \left|\sum_{n\in\sm(Y)}\frac{\chi(n)K(n\alpha)}n\right|
     >\ee^\gamma t-O(\delta+t^{-2}).
\]

By Lemma~\ref{lem:band}, discarding integers with at least two prime factors in
\(\mathcal P\) costs \(O(H^2/t)\). For each prime \(p\le v\), choose a net on
the unit circle of chordal mesh \(\epsilon_p=\delta p/v\) and cardinality at
most \(C_1/\epsilon_p\), and let \(\mathcal F\) be the resulting set of
completely multiplicative functions \(f\) on \(\sm(v)\). Choosing \(f\in\mathcal F\)
nearest to \(\chi\) at each prime \(p\le v\) gives
\[
 \sum_{a\in\sm(v)}\frac{|\chi(a)-f(a)|}{a}
 \le J_v\sum_{p\le v}\frac{\epsilon_p}{p-1}\ll\delta,
\]
since telescoping over prime factors yields
\(\sum_{a\in\sm(v)}\nu_p(a)/a=J_v/(p-1)\). The resulting approximation error
across all retained terms \(n=a\) and \(n=ap\) (\(p\in\mathcal P\)) remains
\(O(\delta)\) because \(\sum_{p\in\mathcal P}p^{-1}\ll H/t\). Moreover,
\[
 \log|\mathcal F|\le \pi(v)\log(C_1/\delta)+\sum_{p\le v}\log(v/p)
 \ll (1+H)v/\log v,
\]
since \(\sum_{p\le v}\log(v/p)=\int_2^v\pi(u)\dd u/u\ll v/\log v\); hence
\(\log(|\mathcal F|\,|\mathcal D|)\ll TE\).

For each pair \((f,\alpha)\in\mathcal F\times\mathcal D\), put
\(A_f(\beta)=\sum_{a\in\sm(v)}f(a)K(a\beta)/a\). By \eqref{eq:envelope},
\(|A_f(\beta)|\le B_v:=\ee^\gamma\log v+\log 2+C_2(\log\log v)/\log v\) for a
sufficiently large constant \(C_2\). Applying Lemma~\ref{lem:band}, we see that
at least one pair \((f,\alpha)\) satisfies
\begin{equation}\label{fxod:necessary}
 \left|\sum_{p\in\mathcal P}c_p\frac{\chi(p)}p\right|>h,\qquad
 c_p=\frac{A_f(p\alpha)}{B_v},\qquad
 h=\frac{\ee^\gamma t-r}{B_v}-1,
\end{equation}
where \(|c_p|\le1\), \(0\le r\ll E\) is independent of \(\chi,f,\alpha\), and
\(th=H-\eta+O(E)\).

\subsection{The complex moment}
Fix a pair \((f,\alpha)\) and write \(W_\chi=\sum_{p\in\mathcal P}c_p\chi(p)/p\).
Let \(X=c\ee^t\) with \(c>0\) fixed, and set \(k=\lfloor Xh/2\rfloor\). Since
\(k\log Y\ll H\ee^t=o(\log q)\), every product of \(k\) primes from
\(\mathcal P\) is strictly less than \(q\). When we average \(|W_\chi|^{2k}\)
over all characters modulo \(q\), orthogonality forces the products on the two
sides to be congruent modulo \(q\), and hence equal. Counting orderings and
including all degrees in the product of the power series for \(I_0\) gives
\[
 \EE|W_\chi|^{2k}
 =(k!)^2\!\!\sum_{\substack{j_p\ge0\\\sum j_p=k}}
       \prod_{p\in\mathcal P}\frac{(|c_p|/p)^{2j_p}}{(j_p!)^2}
 \le(k!)^2(2/X)^{2k}\prod_{p\in\mathcal P}I_0(X/p).
\]
By Markov's inequality and Stirling's formula,
\[
 \log\PP(|W_\chi|>h)\le -Xh+\sum_{p\in\mathcal P}\log I_0(X/p)
                                      +O(\log(2k)).
\]

Evaluating the prime sum via Lemma~\ref{lem:integral} and inserting
\(th=H-\eta+O(E)\) yields
\[
 \log\PP(|W_\chi|>h)\le -Tc(1+A-\eta-\log c)+O_c(TE).
\]
Choosing the optimal value \(c=\kappa:=\ee^{A-\eta}\), summing over
\((f,\alpha)\in\mathcal F\times\mathcal D\) and restricting to odd characters
adds at most \(O(TE)\) to the exponent. Since \(\kappa<2\), the exceptional set
of probability \(O(\ee^{-2T})\) is negligible, and we obtain
\begin{equation}\label{fxod:upper}
 -\log\Phi_q^-(t)\ge \kappa T(1-O(E)).
\end{equation}

\subsection{Projection near the midpoint and the lower bound}
\begin{theorem}\label{thm:local}
Let \(s\to\infty\) with \(s\le\log\log q-C\) for a sufficiently large absolute
constant \(C\). Among odd characters modulo \(q\) with
\(|L(1,\chi)|>\ee^\gamma s\), there is a subset of relative size
\(1-O(\exp(-\ee^s/s))\) on which, for every fixed \(c\ge4\), writing
\(I=\{h\in\mathbb Z:|h/q-1/2|\le s^{-c}\}\) and
\(G(\chi)=\sum_{a=1}^q\chi(a)e(a/q)\), we have
\begin{align}
 \frac1{|I|}\sum_{h\in I}
  \left|\frac{\pi i S_\chi(h)}{G(\chi)}-L(1,\bar\chi)-\log 2\right|
       &\ll_c \frac{(\log s)\sqrt{\log\log s}}{\sqrt s},
          \label{fxod:mean}\\
 m(\chi)&\ge\ee^{-\gamma}|L(1,\chi)|+\eta-O((\log s)^2/s).
          \label{fxod:local}
\end{align}
\end{theorem}
\begin{proof}
Consider the subset provided by \cite[Theorem 1.2]{BGGK}. Set \(\psi=\bar\chi\),
\(L=L(1,\psi)\), \(y=\exp(s+c_0)\) (with \(c_0\) as in that theorem) and
\(U_x=\prod_{p\le x}(1-\psi(p)/p)^{-1}\). By \cite[(4.3)--(4.5)]{BGGK},
\(L=U_y+O(1)\) and
\[
 \sum_{p\le y}\sum_{j\ge1}\frac{1-\Re(\psi(p)^j)}{jp^j}\ll 1/s.
\]
Hence \(\log(J_x/|U_x|)\ll 1/s\) for \(10\le x\le y\). Using
\(|\Im u|^2\le2(1-\Re u)\) for \(|u|=1\) and Cauchy--Schwarz, we deduce that
\(|\arg U_x|\ll\sqrt{(\log\log x)/s}\), and therefore
\(|\theta|\ll\sqrt{(\log s)/s}\) where \(\theta=\arg L\).

Fix \(c\ge4\) and put \(B=s^c\), \(z=B^2\). Extending the sum to \(z\)-smooth
integers and applying the bounds on \(U_z\) together with Cauchy--Schwarz gives
\[
 R_z:=\sum_{n\le z}\frac{1-\Re\psi(n)}n
 \le J_z-\Re U_z\ll\frac{(\log z)(1+\log\log z)}s,\qquad
 \sum_{n\le z}\frac{|1-\psi(n)|}n\ll\sqrt{R_z\log z}.
\]
Projecting in the direction of \(L\) then yields
\[
 \sum_{n\le z}\frac{|\Re(\ee^{-i\theta}(\psi(n)-1))|}n
 \ll R_z+|\theta|\sqrt{R_z\log z}\ll_c\frac{(\log s)^2}{s}.
\]

Write \(F(h)=\pi i S_\chi(h)/G(\chi)\). For \(h\in I\), the Fourier identity
\cite[(4.7)]{BGGK} gives
\[
 F(h)=L+\log 2-\sum_{n\le q}\frac{(\psi(n)-1)\cos(2\pi nh/q)}n
                 +O(B^{-2}+q^{-1/2}\log q),
\]
where we used
\(\sum_{n\le q}\cos(2\pi nh/q)/n=-\log(2\sin(\pi h/q))+O(1/q)=-\log 2+O(B^{-2}+q^{-1})\).
By discrete Parseval, the mean square over \(I\) of the tail \(n>z\) is
\(O((q/|I|)\sum_{n>z}n^{-2})=O(B/z)\), since at most two signed frequencies
fall in any residue class modulo \(q\). Combining this with the short-sum bound
and Cauchy--Schwarz proves \eqref{fxod:mean}.

Projecting the same identity onto \(\ee^{i\theta}\) gives
\(\ee^\gamma m(\chi)\ge |L|+(\log 2)\cos\theta-O_c((\log s)^2/s)\). Taking
\(c=4\) and noting that \(1-\cos\theta\ll(\log s)/s\) yields \eqref{fxod:local}.
\end{proof}

Returning to the proof of Theorem~\ref{thm:fixed}, set
\(s=t-\eta+C_3(\log t)^2/t\) with \(C_3\) sufficiently large. By
\eqref{fxod:local}, every character in the subset of Theorem~\ref{thm:local}
satisfies \(m(\chi)>t\). The \(L\)-value distribution for odd characters
\cite[Theorem 4.1, \(b=1\)]{BGGK} gives
\[
 -\log\PP_-\bigl(|L(1,\chi)|>\ee^\gamma s\bigr)
 =\frac{\ee^{s+A}}s
  \left(1+O\bigl(s^{-1/2}+\exp(-(\log\log q-s)/2)\bigr)\right),
\]
whence \(-\log\Phi_q^-(t)\le\kappa T(1+O(t^{-1/2}+\ee^{-\Delta/2}))\). Together
with \eqref{fxod:upper}, this establishes \eqref{main:fixedodd} and the
accompanying lower bound. Since \(\Phi_q(t)=(1+o(1))\Phi_q^-(t)/2\) by
\cite[Theorem 2.1(1)]{BGGK}, the same asymptotic holds for \(-\log\Phi_q(t)\).

Note also that, uniformly for \(1\le t\le\log\log q-M\) with \(M\ge4\),
\[
 -\log\Phi_q(t)\le \kappa\,\frac{\ee^t}{t}
             \left(1+O(t^{-1/2}+\ee^{-M/2})\right).
\]
Indeed, for large \(t\) and \(M\ge C\) this follows from the argument above
using \(\Phi_q(t)\ge\Phi_q^-(t)/2\), whereas for bounded \(t\) or \(4\le M<C\)
it is already contained in \cite[Theorem 1.1]{BGGK}.

\section{Even characters of prime modulus}\label{sec:fxev}
Set \(t=\sqrt3\,\tau\), \(\Delta=\log\log q-t\) and \(\psi=\chi\xi_3\), with
\(t,\Delta\to\infty\). For any even non-principal character modulo a prime
\(q>3\), evaluating the partial sum at \(q/3\) gives
\begin{equation}\label{eq:fxev-third}
 \frac{\pi}{\ee^\gamma\sqrt q}\left|\sum_{n\le q/3}\chi(n)\right|
      =\frac{\sqrt3}{2\ee^\gamma}|L(1,\psi)|\le m(\chi)
\end{equation}
by \cite[\S4]{BGGK}. Let \(p(s)\) be the number of even non-principal
characters modulo \(q\) satisfying \(|L(1,\psi)|>(2/3)\ee^\gamma s\), divided
by \((q-1)/2\). By the
Granville--Soundararajan distribution \cite{GS06} in the form
\cite[Theorem 4.1, \(b=3\)]{BGGK},
\begin{equation}\label{eq:fxev-law}
 -\log p(s)=\frac{\ee^{s+A}}s
   \left(1+O\bigl(s^{-1/2}+
               \exp(-(\log\log q-s)/2)\bigr)\right)
\end{equation}
for \(s=t+o(1)\) (the omission of the principal character alters \(p(s)\) by at
most \(O(1/q)\)). By \eqref{eq:fxev-third},
\(\Phi_q^+(\tau)\ge p(t)=\exp(-(1+o(1))\ee^{t+A}/t)\).

\paragraph{Localisation and truncation.}
Put \(z=q^{11/21}\), \(y_0=\exp(t+c_*)\), \(y=\ee^t t^2\) and \(\ell=\log y\),
where \(c_*\) is as in \cite[\S8]{BGGK}. Intersect the subset of relative size
\(1-o(1)\) of the even tail given by \cite[Theorem 2.3]{BGGK} with the set of
characters satisfying
\[
 \sup_{\beta\in[0,1]}
 \left|\sum_{\substack{n\le z\\n\notin\sm(y)}}
              \frac{\chi(n)e(n\beta)}n\right|\le\ee^\gamma t^{-1/2}.
\]
Since \(1/\log y\le t^{-1/2}\le1\) and \(y\le z\), \cite[Theorem 4.2]{BGGK}
shows that this extra condition excludes a proportion
\(\ll\exp(-(1+o(1))\ee^t)+q^{-1/(500\log\log q)}=o(\Phi_q^+(\tau))\) of all
even characters (as \(\ee^\Delta t/(500(t+\Delta))\to\infty\)), so a proportion
\(1-o(1)\) of the even tail remains.

Fix a character in this retained set and a maximising endpoint
\(\alpha=N_\chi/q\), with rational approximant \(a/3\) (\(a\in\{1,2\}\)) from
the structure theorem. Set \(N=|3\alpha-a|^{-1}\). The bounds preceding (8.4)
and in (8.5) of \cite{BGGK} give, initially with \(y_0\) in place of \(y\),
\begin{equation}\label{eq:fxev-input}
 T_y(N)\ll\log\ell,\qquad
 D_y:=\sum_{\substack{p\le y\\p\ne3}}\sum_{j\ge1}
            \frac{|1-\psi(p)^j|}{p^j}\ll\frac{\log\ell}{\sqrt\ell}.
\end{equation}
Passing from \(y_0\) to \(y\) increases the total smooth harmonic mass by
\(O(\log t)\) by Mertens' formula, and adds at most
\(O(\sum_{y_0<p\le y}1/p)=O((\log t)/t)\) to \(D_y\), so \eqref{eq:fxev-input}
holds at \(y\).

Put \(V_N=\sum_{n\le N,\,n\in\sm(y)}\psi(n)/n\) and
\(V=\sum_{n\in\sm(y)}\psi(n)/n\). Truncating P\'olya's expansion at \(\alpha\)
to \(n\le z\) incurs an error \(O(q^{-1/43})\) in the normalised sum by
\cite[(1.9), \S4]{BGGK}, and pairing opposite frequencies leaves a sine sum
whose non-smooth part is \(O(t^{-1/2})\). For the smooth part,
Lemma~\ref{lem:endpoint} applies with \(f=\chi\) by \eqref{eq:fxev-input}; its
cutoff \(W=y^w\) satisfies \(W<z\), so the smooth terms beyond \(z\) have mass
\(o(1)\). Using \(\sin(2\pi an/3)=(\sqrt3/2)\xi_3(a)\xi_3(n)\) (and noting that
conjugating \(\chi\) preserves the modulus), we obtain
\begin{equation}\label{eq:fxev-trunc}
 m(\chi)=\frac{\sqrt3}{2\ee^\gamma}|V_N|+o(1).
\end{equation}

\paragraph{The direction of the omitted sum.}
We claim that
\begin{equation}\label{eq:fxev-direction}
 V-V_N=T_y(N)+o(1),\qquad |V_N|\le |V|+o(1).
\end{equation}
If \(N\ge W\), both \(V-V_N\) and \(T_y(N)\) are \(o(1)\) by
Lemma~\ref{lem:endpoint}. Suppose \(N<W\). Summing the density estimate of
Lemma~\ref{lem:endpoint} over dyadic intervals in \((N/y,N]\) gives
\[
 T_y(N/y)\le T_y(N)+O(\ell)\ell^{-1+o(1)}=\ell^{o(1)}.
\]
For \(n\in\sm(y)\) with \(3\nmid n\), telescoping over exact prime powers yields
\(|1-\psi(n)|\le\sum_{p^j\parallel n}|1-\psi(p)^j|\). When \(n>N\), the cofactor
\(n/p^j\) exceeds \(N/y\) whenever \(p^j\le y\), while for \(p^j>y\) we bound
the cofactor sum by \(J_y\ll\ell\). Thus
\[
 \sum_{\substack{n>N,\;n\in\sm(y)\\3\nmid n}}
              \frac{|1-\psi(n)|}{n}
 \ll D_y T_y(N/y)+
 \ell\sum_{\substack{p\le y,\ j\ge2\\p^j>y}}p^{-j}=o(1),
\]
since the last sum is \(O(y^{-1/2})\) (splitting at \(p=\sqrt y\)). This gives
the first part of \eqref{eq:fxev-direction}.

Furthermore, \(\log V\) differs from
\(\log\prod_{p\le y,\,p\ne3}(1-1/p)^{-1}\) by at most \(D_y=o(1)\), so
\(\Re V\sim(2/3)\ee^\gamma\ell\). Since \(0\le T_y(N)\ll\log\ell\), the
identity \(|V-T_y(N)|^2=|V|^2-2T_y(N)\Re V+T_y(N)^2\) implies
\(|V-T_y(N)|\le|V|\) for sufficiently large \(t\), yielding the second part of
\eqref{eq:fxev-direction}.

Finally, \(V=L(1,\psi)+o(1)\) uniformly on the retained set. Indeed, \(\psi\)
is primitive of conductor \(3q\), so partial summation and the
P\'olya--Vinogradov inequality bound the tail of \(L(1,\psi)\) beyond \(z\) by
\(O(\sqrt q\log q/z)=o(1)\). Writing
\(\xi_3(n)=(e(n/3)-e(-n/3))/(i\sqrt3)\) bounds the non-smooth part of the
finite sum by \(O(t^{-1/2})\), and the smooth tail beyond \(z\) is \(o(1)\).

Combining \eqref{eq:fxev-third}, \eqref{eq:fxev-trunc} and
\eqref{eq:fxev-direction} establishes \eqref{main:height} on a proportion
\(1-o(1)\) of the even tail. Consequently there exists \(h=o(1)\), \(h\ge0\),
such that
\[
 p(t)\le \Phi_q^+(\tau),\qquad
 (1-o(1))\Phi_q^+(\tau)\le p(t-h),
\]
and applying \eqref{eq:fxev-law} at both thresholds proves
\eqref{main:fixedeven}.

\section{Fundamental discriminants}\label{sec:quadratic}
In this section \(\PP_\pm\) denotes the uniform measure on
\(\mathcal F^\pm(x)\). We set \(t=\tau\) for \(d<0\) and \(t=\sqrt3\,\tau\)
for \(d>0\), and work uniformly in the range
\[
 t\to\infty,\qquad t\le R(x)-C,\qquad R(x)=\log_2x+\log_5x-\log_4x,
\]
with a sufficiently large absolute constant \(C\). For the upper bounds we put
\[
 T=\ee^t/t,\qquad H=\tfrac14\log\log t,\qquad
 v=\ee^{t-H},\qquad Y=\ee^{t+H},\qquad Z=x^{21/40}.
\]

\subsection{Control of the Fourier remainder}
With \(\delta=\ee^{-H/4}\), we claim that for either sign,
\begin{equation}\label{quad:sieve}
 \PP_\pm\left(\sup_\alpha\left|\sum_{\substack{n\le Z\\n\notin\sm(Y)}}
  \frac{\chi_d(n)e(n\alpha)}n\right|>\delta\right)
 \le \exp(-\omega(1)T),
\end{equation}
where \(\omega(1)\to\infty\) uniformly in the stated range. To prove this, put
\(k=\lceil T\rceil\) and \(V=\exp(C_0\log_2x\log_3x/\log_4x)\) with \(C_0\) as
in \cite[Proposition 4.5]{Lam}. Since \(\ee^t/t\) is increasing for \(t>1\),
the condition \(t\le R(x)-C\) implies
\[
 k\le (1+o(1))\frac{\ee^{-C}\log x\log_4x}{\log_2x\log_3x}
       \le\frac{\log x}{3\log V},
\]
and \(k\log k/10\le Y\le k^2\) since \(k\sim\ee^t/t\) and \(H=o(t)\). Applying
\cite[Proposition 4.5]{Lam} (with multiplicative weight \(1\)) and Markov's
inequality at \(\delta/2\), the proportion of discriminants for which the
subsum over \(n\le V\) exceeds \(\delta/2\) in modulus at some \(\alpha\) is
\[
 \ll\left(\frac{C_1 k\log Y}{Y\delta^2}\right)^k
     +\left(\frac{C_1}{\delta^2(\log k)^{10}}\right)^k
      =\exp(-\omega(1)T),
\]
as the two bases are \(O(\ee^{-H/2})\) and \(O(\ee^{H/2}/t^{10})\). For
\(V<n\le Z\), Lamzouri's dyadic bound \cite[(4-20)--(4-21)]{Lam} with
coefficients \(\ind_{n\notin\sm(Y)}\) shows that the supremum over \(\alpha\)
is \(O(\log_4x/(\log_2x\log_3x))=o(\delta)\) outside a set of proportion
\(O(\exp(-\log x\log_4x/(20\log_2x)))\), whose negative logarithm is
\(\gg T\log_3x\). This proves \eqref{quad:sieve}.

Discriminants with \(|d|<x^{0.99}\) also have probability
\(\exp(-\omega(1)T)\) and may be discarded. For the remaining \(d\) outside the
exceptional set of \eqref{quad:sieve}, pairing opposite frequencies in the
finite P\'olya expansion \cite[(2-1)--(2-2)]{Lam} gives the kernels
\(K_-(u)=1-\cos(2\pi u)\) and \(K_+(u)=\sin(2\pi u)\). Taking \(\alpha\) to be
a maximising endpoint yields
\begin{equation}\label{quad:fourier}
 \ee^\gamma m(\chi_d)=\left|\sum_{n\in\sm(Y)}
            \frac{\chi_d(n)K_\pm(n\alpha)}n\right|+o(1),
\end{equation}
since the truncation error is \(O(x^{-0.01})\), the non-smooth terms contribute
\(O(\delta)\), and extending the smooth sum beyond \(Z\) costs \(o(1)\) by
\cite[Lemma 3.2]{BGGK} (as \(Y^{4\log t}<Z\)).

\subsection{The two kernels}
When \(d<0\), we set \(w(n)=K_-(n\alpha)\) in \eqref{quad:fourier}. By the
discretisation estimate of Section~\ref{sec:common}, restricting \(\alpha\) to
a mesh of spacing \(Y^{-8\log t}\) costs \(o(1)\) and leaves
\(\exp(O(t\log t))\) choices of \(w\).

When \(d>0\), by \cite[Theorem 1.3]{DWZ} a proportion \(1-o(1)\) of the
positive tail has a maximising endpoint \(\alpha\) near \(a/3\) with
\(a\in\{1,2\}\). Setting \(N=|3\alpha-a|^{-1}\) (or \(\infty\) if
\(3\alpha=a\)), the first equality in \cite[(23)]{DWZ} with
\(y_0=\exp(t+c_0)\) gives \(T_{y_0}(N)\ll\log t\). Increasing \(y_0\) to \(Y\)
adds \(O(1+H)\) by Mertens' formula, so Lemma~\ref{lem:endpoint} applies to
\(\chi_d\). For discriminants also satisfying \eqref{quad:sieve}, the sine
identity at \(a/3\) reduces \eqref{quad:fourier} to
\begin{equation}\label{quad:trunc}
 \ee^\gamma m(\chi_d)=\frac{\sqrt3}{2}
      \left|\sum_{\substack{n\in\sm(Y)\\n\le L}}
                         \frac{\chi_d(n)\xi_3(n)}n\right|+o(1),
\end{equation}
where \(L=\lfloor\min(N,W)\rfloor\). Since \(\log W\ll t\log t\), the kernel
\(w(n)=\xi_3(n)\ind_{n\le L}\) ranges over at most \(\exp(o(T))\) choices.

Set \(b_-=\ee^\gamma\), \(b_+=2\ee^\gamma/3\), \(a_-=\eta\) and \(a_+=0\). In
either parity class, every discriminant in the retained portion of the tail
gives a reduced sum exceeding \(b_\pm t-o(1)\) in modulus for at least one
kernel \(w\) in the family above. For \(j=1\) or a prime \(v<j\le Y\), write
\[
 A_j=\sum_{n\in\sm(v)}\frac{\chi_d(n)w(nj)}n.
\]
For \(d<0\), \eqref{eq:envelope} bounds \(|A_j|\) by
\(B_-=\ee^\gamma\log v+\log 2+O((\log\log v)/\log v)\). For \(d>0\),
\(\xi_3\) removes multiples of \(3\), so \(|A_j|\) is bounded by
\(B_+=(2/3)J_v=b_+\log v+o(1)\). Thus \(B_\pm=b_\pm(t-H+a_\pm)+o(1)\) uniformly
in \(j\) and \(w\). Since \(H^2/t=o(1)\), Lemma~\ref{lem:band} implies that
some kernel satisfies
\begin{equation}\label{quad:band}
 \left|\sum_{v<p\le Y}\frac{c_p\chi_d(p)}p\right|>h_\pm,
 \qquad c_p=A_p/B_\pm,\qquad t h_\pm=H-a_\pm+o(1).
\end{equation}
Here \(h_\pm\) is deterministic with a uniform error term, and for each fixed
kernel the real coefficients \(c_p\) satisfy \(|c_p|\le1\) and depend only on
the values \(\chi_d(p)\) for \(p\le v\).

\subsection{Averaging over residue classes}
Put \(Q=8\prod_{2<p\le Y}p\). In our range of \(t\),
\[
 \frac{Y}{\log x}\ll \frac{\log_4x}{\log_3x}(\log t)^{1/4}
         \ll \frac{\log_4x}{(\log_3x)^{3/4}}=o(1),
\]
so \(Q=x^{o(1)}\). Whether \eqref{quad:band} holds for some kernel depends only
on \(d\bmod Q\). Because each residue class modulo \(Q\) contains at most
\(x/Q+1\) integers of a given sign in \([-x,x]\) and
\(|\mathcal F^\pm(x)|\sim 3x/\pi^2\), it suffices to bound the probability of
this event for a uniform residue modulo \(Q\), up to a constant factor.

Condition on the residue modulo \(8\) and modulo each odd prime \(p\le v\),
which fixes all \(c_p\) for a given kernel. By the Chinese remainder theorem,
the coordinates modulo the remaining primes \(p\in(v,Y]\) are independent, and
\((d/p)\) equals \(0\) with probability \(1/p\) and \(\pm1\) with probability
\((1-1/p)/2\) each. For any \(X>0\), the exponential moment of either sign of
the sum in \eqref{quad:band} is therefore at most
\(\prod_{v<p\le Y}\cosh(X/p)\), uniformly in the conditioning. Applying
Markov's inequality and summing over both signs and all kernels bounds the
probability by
\[
 \exp\left(-Xh_\pm+\sum_{v<p\le Y}\log\cosh(X/p)+o(T)\right).
\]
Setting \(X=c\ee^t\) and invoking Lemma~\ref{lem:integral} with
\(F_{\mathrm{real}}(u)=\log\cosh u\) gives the exponent
\(-cT(1-a_\pm-B_0-\log c+o(1))\). The choice \(c=\exp(-a_\pm-B_0)\) yields the
desired upper bounds for both \(\Psi_x^-(t)\) and \(\Psi_x^+(t/\sqrt3)\), since
the discarded sets of probability \(\exp(-\omega(1)T)\) are negligible and the
positive-discriminant bound covers a proportion \(1-o(1)\) of the tail.

\subsection{The lower probability bounds}
For \(d<0\), put \(s=t-\eta+K/t\) (with \(K>0\) chosen below) and
\(y=\exp(s+c)\), selecting \(c\) sufficiently large and then increasing \(C\)
so that \(y\) lies in the range of \cite[Theorem 2.1]{Lam}. By
\cite[Theorem 2.2, \(b=1\)]{Lam},
\[
 -\log\PP_-\!\left(L(1,\chi_d)>\ee^\gamma s\right)
       =\frac{\ee^{s-B_0}}s\bigl(1+O(1/s)\bigr),
\]
the additional error \(\exp(-\ee^M)\) with \(M=\log_2x+\log_4x-20-s\) being
absorbed into \(O(1/s)\) since \(\ee^M/\log s\to\infty\). Discard those \(d\)
with \(|d|<x^{0.99}\) or
\(\bigl|\sum_{n\le Z,\,n\notin\sm(y)}\chi_d(n)/n\bigr|>\ee^\gamma\). By
\cite[Theorem 2.1]{Lam} (at frequency \(0\)), the total probability discarded
is \(O\bigl(x^{-0.01}+\exp(-(1+o(1))y/(2\log y))\bigr)\). Since
\(\ee^c/2>\ee^{-B_0}\) and \(\ee^s/s=o(\log x)\), this removes only a
proportion \(o(1)\) of the large-\(L\) event.

For any remaining discriminant, write \(L_d=L(1,\chi_d)\) and
\(U_y=\prod_{p\le y}(1-\chi_d(p)/p)^{-1}\). Truncating \(L(1,\chi_d)\) at
\(Z\) via P\'olya--Vinogradov, using the non-smooth bound above and estimating
the smooth tail by \cite[(2-10)]{Lam} yields \(L_d=U_y+O(1)\). Since
\(L_d>\ee^\gamma s\) and \(J_y=\ee^\gamma\log y+O(1)\), we obtain
\[
 \sum_{p\le y}\frac{1-\chi_d(p)}p\le \log(J_y/U_y)\ll 1/s,
\]
as all higher prime-power terms in \(\log(J_y/U_y)\) are non-negative. Each
prime with \(\chi_d(p)\ne1\) contributes at least \(1/p\), so \(\chi_d(n)=1\)
for all \(n\le N:=\lfloor c_1 s\rfloor\) provided \(c_1>0\) is a sufficiently
small constant.

Average the odd P\'olya expansion \cite[(2-1)]{Lam} for
\(S_{\chi_d}(\alpha|d|)\) against the Fej\'er kernel
\(N^{-1}\bigl|\sum_{j=0}^{N-1}e(j(\alpha-1/2))\bigr|^2\) on \([0,1]\), which
is non-negative, has integral \(1\) and \(n\)-th Fourier coefficient
\((-1)^n(1-|n|/N)_+\). Multiplying by \(\pi i/G(\chi_d)\) (where
\(|G(\chi_d)|=\sqrt{|d|}\)), the constant term is
\(\sum_{n\le Z}\chi_d(n)/n=L_d+O(x^{-0.01})\) by P\'olya--Vinogradov, the
uniform Fourier error contributes \(O(x^{-0.01})\), and only frequencies
\(0<n<N\) survive, where \(\chi_d(n)=1\). Bounding the average by the maximum
gives
\[
 \ee^\gamma m(\chi_d)\ge
 L_d-\sum_{n<N}\frac{(-1)^n}{n}(1-n/N)-O(x^{-0.01})
 \ge L_d+\log 2-O(1/s),
\]
using the alternating series test and \(\bigl|\sum_{n<N}(-1)^n\bigr|\le1\).
Choosing \(K\) large enough forces \(m(\chi_d)>t\) on the entire retained
event, and substituting \(s\) into the \(L\)-value estimate gives
\eqref{main:quadlower}. For \(d>0\), the corresponding lower probability bound
with exponent \((\ee^{t-B_0}/t)(1+O(1/t))\) is given by
\cite[Theorem 1.2]{Lam}. Combined with the upper bounds of the previous
subsection, this proves \eqref{main:quadodd} and \eqref{main:quadeven}.

\subsection{The height at one third of a positive discriminant}
Intersect the set \(\mathcal C_x^+(\tau)\) of \cite[Theorem 1.3]{DWZ} with
those \(d\ge x^{0.99}\) satisfying \eqref{quad:sieve}. Since
\(\Psi_x^+(t/\sqrt3)\ge\exp(-O(T))\) by \cite[Theorem 1.2]{Lam}, this
intersection accounts for a proportion \(1-o(1)\) of the positive tail.

Put \(\psi=\chi_d\xi_3\), and let \(N\) be the cutoff at the maximising
endpoint, with \(y_0=\exp(t+c_0)\) and \(Y=\exp(t+H)\) as above. We already
have \(T_Y(N)\ll\log t\). By the Euler-product estimate following
\cite[(23)]{DWZ}, \(\sum_{p\le y_0,\,p\ne3}(1-\psi(p))/p\ll(\log t)/t\). Since
\(\psi(p)\in\{0,1,-1\}\), we have
\(\sum_{j\ge1}|1-\psi(p)^j|/p^j\le(1-\psi(p))/(p-1)\). Adding the primes
\(y_0<p\le Y\) via Mertens' formula contributes \(O((1+H)/t)\), giving
\(D_Y\ll(\log t)/t\) in the notation of \eqref{eq:fxev-input}. Writing
\(U=\sum_{n\in\sm(Y)}\psi(n)/n\) and
\(U_N=\sum_{n\le N,\,n\in\sm(Y)}\psi(n)/n\), the argument proving
\eqref{eq:fxev-direction} applies unchanged (as \(\log Y\sim t\)) and yields
\(U-U_N=T_Y(N)+o(1)\) and \(|U_N|\le|U|+o(1)\). By Lemma~\ref{lem:endpoint},
the smooth tail beyond \(W\) is \(o(1)\), so the sum in \eqref{quad:trunc}
equals \(U_N+o(1)\).

When \(3\nmid d\), the character \(\psi\) is primitive of conductor \(3d\);
when \(3\mid d\), \(D=-d/3\) is a fundamental discriminant and
\(\psi(n)=\chi_D(n)\ind_{3\nmid n}\), so
\(S_\psi(u)=S_{\chi_D}(u)-\chi_D(3)S_{\chi_D}(u/3)\). In either case,
P\'olya--Vinogradov and partial summation bound the tail of \(L(1,\psi)\)
beyond \(Z\) by \(O(\sqrt x\log x/Z)=o(1)\). For \(n\le Z\), writing
\(\xi_3(n)=(e(n/3)-e(-n/3))/(i\sqrt3)\) bounds the non-smooth contribution by
\(O(\delta)\) via \eqref{quad:sieve}, and the smooth tail beyond \(Z\) is
\(o(1)\) as in \eqref{quad:fourier}. Hence \(L(1,\psi)=U+o(1)\) uniformly on
the retained set.

Finally, evaluating the even P\'olya expansion at \(d/3\) gives
\[
 \frac{\pi}{\ee^\gamma\sqrt d}|S_{\chi_d}(d/3)|
     =\frac{\sqrt3}{2\ee^\gamma}|L(1,\psi)|\le m(\chi_d),
\]
as in \cite[(2-12)]{Lam} (when \(3\mid d\), \(\chi_d(d/3)=0\) so there is no
jump at the endpoint and the same identity holds). Combining this with
\eqref{quad:trunc} and \(|U_N|\le|U|+o(1)\) proves \eqref{main:quadheight}.

\bigskip
\subsection*{Declaration of AI Use}
Large language models were used to assist in the preparation of this manuscript, including exploration of mathematical ideas and language polishing. The authors have reviewed and verified all AI-assisted content and take full responsibility for the accuracy, originality, and mathematical correctness of the work.

\begingroup
\small\raggedright
\address{(Zikang Dong) School of Mathematical Sciences, Soochow University, Suzhou 215006, P. R. China}
\email{zikangdong@gmail.com}
\address{(Weijia Wang) School of Mathematics, Shandong University, Jinan 250100, P. R. China}
\email{weijiawang@amss.ac.cn}
\address{(Hao Zhang) School of Mathematics, Hunan University, Changsha 410082, P. R. China}
\email{zhanghaomath@hnu.edu.cn}
\address{(Shengbo Zhao) School of Mathematical Sciences, Key Laboratory of Intelligent Computing and Applications (Tongji University), Ministry of Education, Tongji University, Shanghai 200092, China}
\email{shengbozhao@hotmail.com}
\endgroup
\end{document}